\documentclass[reqno]{amsart}

\usepackage[T1]{fontenc}
\usepackage{lmodern}
\usepackage{amsfonts,amssymb,amsmath,amsthm,mathtools}
\usepackage{microtype}
\usepackage[colorlinks,linkcolor=blue,citecolor=blue,urlcolor=blue]{hyperref}
\hypersetup{pdftitle={Global second derivative estimates for k-Hessian equations with general right-hand sides},pdfauthor={Changyu Ren, Zhizhang Wang, Shiqi Yin}}
\allowdisplaybreaks[4]
\theoremstyle{plain}
\newtheorem{theorem}{Theorem}[section]
\newtheorem{lemma}[theorem]{Lemma}
\newtheorem{proposition}[theorem]{Proposition}

\theoremstyle{remark}

\numberwithin{equation}{section}

\begin{document}

\title[Global second derivative estimates for Hessian equations]{Global second derivative estimates for $k$-Hessian equations with general right-hand sides}

\author[C. Ren]{Changyu Ren}
\address[C. Ren]{School of Mathematics\\
Jilin University,\newline
\hspace*{\parindent}130012 Changchun\\
P.R. China}
\email{rency@jlu.edu.cn}

\author[Z. Wang]{Zhizhang Wang}
\address[Z. Wang]{School of Mathematical Sciences\\
Fudan University,\newline
\hspace*{\parindent}200433 Shanghai\\
P.R. China}
\email{zzwang@fudan.edu.cn}

\author[S. Yin]{Shiqi Yin}
\address[S. Yin]{School of Mathematical Sciences\\
Fudan University,\newline
\hspace*{\parindent}200433 Shanghai\\
P.R. China}
\email{sqyin25@m.fudan.edu.cn}

\thanks{Research of the first author is supported by NSFC Grant No. 12571216 and the second author is
supported by NSFC Grants No. 12141105.}

\date{}
\subjclass[2020]{35J60, 35B45}
\keywords{$k$-Hessian equation, global second derivative estimate, Newton tensor, admissible solution}

\begin{abstract}
    We prove a global second derivative estimate for $k$-admissible solutions of $\sigma_k( D^2 u ) = f( x, u, D u ) > 0$ in a smooth bounded domain $\Omega \subset \mathbb R^n$, for every $2 \leqslant k \leqslant n$, without any convexity assumption on $f$ with respect to the gradient term.
  \end{abstract}

\maketitle

\section{Introduction}
\label{sec:introduction}

Let $\sigma_k$ be the $k$th elementary symmetric polynomial of the eigenvalues of a real symmetric matrix. We study the equation
\begin{align}
    \sigma_k( D^2 u ) = f( x, u, D u ) > 0 \quad \text{in } \Omega, \label{eq:main-equation}
\end{align}
on the Garding's cone  $\Gamma_k$, where $\sigma_j( D^2 u ) > 0$ for $1 \leqslant j \leqslant k$. This condition allows negative eigenvalues when $k < n$. For a solution whose value and gradient are bounded, how large can its second derivatives become in the interior once their boundary values are known? Write
\[
    B \coloneqq \sup_{\partial \Omega} \lVert D^2 u \rVert.
\]
We seek a bound proportional to $1 + B$ with a coefficient uniform over solutions on a fixed domain. Here $B$ includes the tangential, mixed, and normal second derivatives. We write $\lvert \cdot \rvert$ for the Frobenius norm of a matrix and $\lVert \cdot \rVert$ for its operator norm.

When $k = n$, equation~\eqref{eq:main-equation} reduces to the Monge--Amp\`ere equation, and admissibility means that $D^2 u$ is positive definite. Caffarelli, Nirenberg, and Spruck \cite[Section~7(d)]{cnsma} applied the maximum principle to a weighted directional second derivative to bound the Hessian by $C ( 1 + B )$, even for gradient-dependent right hand side function. Trudinger and Wang \cite[Theorem~3.1]{tw} obtained a related estimate for augmented Monge--Amp\`ere equations under their regularity and barrier conditions.

\raggedbottom
For $1 < k < n$, the classical approach to the Dirichlet problem is to estimate $B$ from the boundary data and the geometry of $\partial \Omega$, and then to control the interior second derivatives in terms of $B$. For smooth positive $f = f( x )$, Caffarelli, Nirenberg, and Spruck \cite[Theorem~3]{cns} proved solvability for smooth Dirichlet data when $\partial \Omega$ is connected and its principal curvature vector lies in $\Gamma_{k-1}$. Trudinger \cite[Theorem~1.1]{trudinger} extended the theory to a wider class of operators, including Hessian quotients. For $f = f( x, u, D u )$, B.~Guan \cite[Theorem~1.2]{guan} obtained solvability under hypotheses that include a strict admissible subsolution and convexity of $f^{1/k}$ in the gradient variable. He subsequently developed the subsolution method on Riemannian manifolds \cite{guan99} and obtained second-order estimates on closed manifolds and on manifolds with boundary \cite{guan14}.

For regular augmented Hessians $D^2 u - A( x, D u )$ with positive right-hand side $b( x, D u )$, Jiang, Trudinger, and Yang \cite[Theorem~1.1]{jty} proved a bound of the form $C ( 1 + B )$ assuming convexity of $b^{1/k}$ in the gradient and the existence of a strictly admissible auxiliary function. In their proof of solvability for $\sigma_k + a \sigma_{k-1}$, $a \geqslant 0$, the first two authors \cite[Remark~4]{rw26} use convexity of $f^{1/k}$ in the gradient only to pass from the boundary estimate to the global one. For $a = 0$, Theorem~\ref{thm:main} supplies this step without the convexity assumption.

Even when $B$ is known, general gradient dependence presents a difficulty. At a point where $e$ is a unit eigenvector for the largest eigenvalue $\lambda_1$ of $D^2 u$, differentiating \eqref{eq:main-equation} twice in the fixed direction $e$ produces the term $\lambda_1^2 D^2_{pp} f[ e, e ]$, which can be negative and quadratic in $\lambda_1$. As the second author explains in the survey \cite[Section~1]{zwang}, a similar difficulty arises for hypersurfaces with prescribed curvature $\sigma_k( \kappa ) = f( X, \nu )$, where $\kappa$ denotes the principal curvatures and $\nu$ the unit normal at $X$. On a graph the normal depends on the gradient. Differentiating it along a unit principal direction introduces a factor of the corresponding principal curvature.

In the prescribed curvature measure problem, the right-hand side $f( X, \nu ) = \langle X, \nu \rangle g( X )$ is linear in the normal variable. Guan, Lin, and Ma \cite{glm} studied this problem for convex bodies. For closed star-shaped $k$-convex hypersurfaces, Guan, Li, and Li \cite[Lemma~3.4 and Theorem~1.1]{gll} established an a priori curvature bound and used it to prove existence for $1 \leqslant k < n$. In Remark~3.5 of \cite{gll}, they asked whether this bound extends to general positive $f( X, \nu )$. They also asked in \cite[(3.16)--(3.17)]{gll} whether every admissible solution of \eqref{eq:main-equation} for $1 < k < n$ satisfies a bound of the form $C ( 1 + B )$, with $C$ depending only on $n$, $k$, the Lipschitz norm of $u$, the $C^{1,1}$ norm of $f$, and a bound for $1/f$.

For general normal dependence, Guan and the first two authors \cite{grw} established curvature estimates for closed convex hypersurfaces for all $k$ and for closed star-shaped $2$-convex hypersurfaces when $k = 2$. They also proved the Euclidean Hessian estimate for $k = 2$ \cite[Section~2]{grw}. Spruck and Xiao \cite{sx} extended the scalar curvature estimate to space forms. The first two authors established curvature estimates for $k = n - 1$ and $k = n - 2$, with corresponding estimates for \eqref{eq:main-equation} in \cite[Corollary~3]{rw19} and \cite[Corollary~5]{rw23}, respectively. Lu and Tsai \cite{lt} later gave a simpler proof of the curvature estimate for $k = n - 1$. For $3 \leqslant k < n <  2k$, the first two author proposed a conjecture in \cite[Conjectue~2]{rw20}, in which the curvature estimate can be reduced to a  concavity inequality. Very recently,  Yan \cite[Theorems~1.2 and~5.1]{yan} and Yang \cite[Theorem~2.1]{yang} respectively proved our concavity inequality and then established the curvature estimate for $2k>n$. For $2k=n$, they \cite{yan, yang2} also respectively   established the curvature estimate to proving a modified concavity inequality.

For solutions with zero Dirichlet data, a Pogorelov estimate takes the form $( -u )^\beta \Delta u \leqslant C$ for some $\beta > 0$. Chou and Wang \cite[Theorem~1.5]{cw} proved such an estimate for $f = f( x, u )$. Sheng, Urbas, and Wang \cite{suw} obtained a related estimate for the curvature of graphs with affine boundary data. For $f = f( x, u )$ with $f^{1/( k - 1 )} \in C^{1,1}$, H.~Jiao and Y.~Jiao \cite[Theorem~3.1]{jj} bounded the Hessian with a power of $\bar u - u$ as a weight, where $\bar u \geqslant u$ is a $k$-convex $C^{1,1}$ comparison function agreeing with $u$ on the boundary. Their constant is independent of $\inf f$.

For gradient-dependent $f$, Li, Ren, and Wang \cite{lrw} treated $k = 2$ and proved the estimate with $\beta = 1$ for $( k + 1 )$-convex solutions of the general $k$-Hessian equation. Tu \cite[Theorem~1.1]{tu} treated admissible solutions for $k = n - 1$, and Zhang \cite[Theorem~1.1]{zhang} treated semiconvex admissible solutions for $2 < k \leqslant n - 1$. The weight vanishes on $\partial \Omega$, so these estimates give little control if the largest Hessian eigenvalue attains its maximum close to the boundary.

We address the Euclidean question of Guan, Li, and Li on a fixed domain, allowing $C$ to depend on $\Omega$.

\flushbottom
\begin{theorem}
    \label{thm:main}
    Let $\Omega \subset \mathbb{R}^n$ be a nonempty smooth bounded domain and let $2 \leqslant k \leqslant n$. Fix $M > 0$, $0 < f_0 \leqslant f_1$, and $K \geqslant 1$. Suppose $f$ is positive and of class $C^2$ on a neighborhood of $\overline{\Omega} \times [ -M, M ] \times \overline{B_M( 0 )}$, with
    \[
        f_0 \leqslant f \leqslant f_1, \quad \lvert D f \rvert \leqslant K, \quad \lVert D^2 f \rVert \leqslant K
    \]
    on this set. The derivatives of $f$ are taken in the independent variables $( x, s, p )$. If $u \in C^4( \Omega ) \cap C^2( \overline{\Omega} )$ is a $k$-admissible solution of \eqref{eq:main-equation} with $\lvert u \rvert, \lvert D u \rvert \leqslant M$, then
    \begin{align}
        \sup_\Omega \lvert D^2 u \rvert \leqslant C ( 1 + \sup_{\partial \Omega} |D^2 u|), \label{eq:main}
    \end{align}
    where $C$ depends only on $n$, $k$, $\Omega$, $M$, $f_0$, $f_1$, and $K$.
\end{theorem}

Now, we give the rough idea of our proof.  Let $W$ be the maximum of the largest eigenvalue $\lambda_1$ of $D^2 u$. When $W / ( 1 + B )$ is sufficiently large, an auxiliary function attains its maximum at a point $z \in \Omega$ with $\lambda_1( z ) \geqslant c W$. We distinguish two cases according to the size of the least eigenvalue $\lambda_n( z )$. If $\lambda_n( z ) \geqslant -\delta \lambda_1( z )$ for a sufficiently small $\delta > 0$, the spectral inequality of Dong, Xu, and Zhang \cite[Lemma~3.1]{dxz} controls the quadratic terms in third derivatives and leads to a contradiction. Consequently, $\lambda_n( z ) < -\delta \lambda_1( z ) \leqslant -c W$, which forces $k < n$.

Applying the linearized operator to $\lvert D u \rvert^2$ leads to the energy density
\[
    E = \operatorname{tr}\big( ( D^2 u )^2 D \sigma_k( D^2 u ) \big) = f \Delta u - ( k + 1 ) \sigma_{k+1}( D^2 u ).
\]
The inequality $E \geqslant ( -\lambda_n )_+^{k+1}$ in \eqref{eq:energy} gives the pointwise lower bound $E( z ) \geqslant c W^{k+1}$. To obtain an integral lower bound, we show that the density is comparably large on a fixed fraction of a small ball. An Alexandrov--Bakelman--Pucci (ABP) contact set argument gives $E \geqslant c W^{k+1}$ on a set of measure at least $c W^{-n}$ in $\Omega \cap B_{1/W}( z )$.

Urbas \cite[Theorems~1.1 and~4.1]{urbas} used a quadratic radial cutoff and the divergence-free structure of the linearized $k$-Hessian operator to derive monotonicity formulas for integrals of $( \Delta u )^{p+1} \sigma_{k-1}( D^2 u )$ over interior balls ($p \geqslant 0$). We use the divergence identities for the Newton tensors $P_{k+1}$ and $P_{k+2}$ to prove logarithmic decay of the normalized integral of $E$. For $d = n - k - 1$ and $R = ( 1 + B )^{-1}$, set
\[
    \Theta( r ) = r^{-d} \int_{\Omega \cap B_r( z )} \left( 1 - \frac{\lvert x - z \rvert^2}{r^2} \right) E \, dx.
\]
We compare the bounds
\[
    \Theta( 2 / W ) \geqslant c, \qquad \Theta( r ) \log \frac{R}{r} \leqslant C \quad ( 0 < r < R ).
\]
The first bound follows from the ABP estimate since the weight is at least $3/4$ on $B_{1/W}( z )$ and $d + k + 1 = n$. Combining the two identities gives a differential inequality for $\Theta$ whose integration yields the second bound. Taking $r = 2 / W$ gives $\log( R W / 2 ) \leqslant C$, as required.

The paper is organized as follows. Section~\ref{sec:preliminaries} records the Newton tensor identities and proves two spectral estimates. Section~\ref{sec:concentration} establishes the concentration of the Hessian energy by a maximum principle argument and the ABP method. Section~\ref{sec:energy} proves the logarithmic decay estimate and completes the proof of Theorem~\ref{thm:main}.

\section{Preliminaries}
\label{sec:preliminaries}

\subsection{Newton tensors and the linearized equation}

For $\lambda = ( \lambda_1, \ldots, \lambda_n )$ we set $\sigma_0 = 1$ and $\sigma_j = 0$ for $j > n$. For a real symmetric matrix, we evaluate $\sigma_j$ on its eigenvalues. We order the eigenvalues of $D^2 u$ so that $\lambda_1 \geqslant \cdots \geqslant \lambda_n$. Recall that $\Gamma_k = \{ \lambda : \sigma_j( \lambda ) > 0,\ 1 \leqslant j \leqslant k \}$. Since $\sigma_1, \sigma_2 > 0$ on $\Gamma_k$ for $k \geqslant 2$, we have
\[
    \lvert D^2 u \rvert^2 = ( \Delta u )^2 - 2 \sigma_2( D^2 u ), \quad \lambda_1 \leqslant \lvert D^2 u \rvert \leqslant \Delta u \leqslant n \lambda_1.
\]
In what follows, $c$ and $C$ denote positive constants depending at most on the data of Theorem~\ref{thm:main}, unless further dependence is indicated.

For $1 \leqslant j \leqslant n$ let $P_j = D \sigma_j( D^2 u )$, with the derivative represented by the trace inner product. We use $P_1 = I$ and $P_{n+1} = 0$. In a principal frame, $P_j$ has diagonal entries $\sigma_{j-1}( \lambda \mid i )$, where an index after the vertical bar denotes a deleted component. The Newton identities give
\begin{align}
    P_{j+1} &= \sigma_j I - ( D^2 u ) P_j, \notag \\
    \operatorname{tr} P_j &= ( n - j + 1 ) \sigma_{j-1}, \quad \operatorname{tr}( ( D^2 u ) P_j ) = j \sigma_j. \label{eq:newton}
\end{align}
The recursion follows by expanding $\sigma_j$ in one component, and the trace identities follow by counting each monomial. The Newton tensor $P_j$ is divergence free: in the alternating-minor expression for $P_j$, differentiating a Hessian factor pairs two terms of opposite sign by symmetry of the third derivatives. Consequently $\operatorname{div}( P_j D u ) = j \sigma_j$. On $\Gamma_k$, deletion of one component gives a vector in $\Gamma_{k-1}$, and each $P_j$ with $j \leqslant k$ is positive definite. We use these properties and the concavity of $\sigma_k^{1/k}$ on $\Gamma_k$ in the form recorded in \cite{wang}.

Write $F = P_k = ( F^{ij} )$, $q = \lvert D u \rvert^2$, and abbreviate $f( x, u, D u )$ by $f$ along the solution. Repeated coordinate indices are summed. The linearized operator with its gradient drift and the associated quadratic energy density are
\[
    L = F^{ij} \partial_{ij} - f_{p_i} \partial_i, \quad E = \operatorname{tr}( ( D^2 u ) F ( D^2 u ) ) = F^{ij} u_{i\ell} u_{j\ell}.
\]
In particular $E = \sum_i F^{ii} \lambda_i^2$ in a principal frame. Two lower bounds for $E$ will play different roles:
\begin{align}
    E = f \Delta u - ( k + 1 ) \sigma_{k+1} \geqslant \frac{k}{n} f \Delta u, \quad E \geqslant ( -\lambda_n )_+^{k+1}. \label{eq:energy}
\end{align}
The identity follows by multiplying the first recursion in \eqref{eq:newton} by $D^2 u$ and taking the trace. When $\sigma_{k+1} > 0$, the spectrum belongs to $\Gamma_{k+1}$, and the Newton inequalities for $\sigma_j / \binom{n}{j}$ give $( k + 1 ) \sigma_{k+1} \leqslant ( n - k ) f \Delta u / n$. The same bound holds immediately when $\sigma_{k+1} \leqslant 0$. For the second inequality suppose $\lambda_n < 0$. Expanding at the last component gives $\sigma_j( \lambda \mid n ) = \sigma_j( \lambda ) - \lambda_n \sigma_{j-1}( \lambda \mid n )$. Starting with $\sigma_0 = 1$ yields $F^{nn} \geqslant ( -\lambda_n )^{k-1}$, so $F^{nn} \lambda_n^2 \geqslant ( -\lambda_n )^{k+1}$.

Differentiating \eqref{eq:main-equation} once yields $L u_i = f_{x_i} + f_s u_i$. If $\lvert a \rvert_F^2 = \langle F a, a \rangle$, the product rule gives
\begin{align}
    L q = 2 E + 2 ( D_x f \cdot D u + f_s q ), \quad \lvert D q \rvert_F^2 \leqslant 4 M^2 E. \label{eq:gradient}
\end{align}
Indeed, $D q = 2 ( D^2 u ) D u$ and $( D^2 u ) F ( D^2 u )$ is positive semidefinite. Bounding $D_x f$ and $f_s$ by $K$ and $\lvert D u \rvert$ by $M$ in the identity for $L q$, we obtain
\[
    \lvert L q - 2 E \rvert \leqslant 2 K ( \lvert D u \rvert + \lvert D u \rvert^2 ) \leqslant C_q, \quad C_q \coloneqq 2 K M ( 1 + M ).
\]

For a fixed unit vector $e$, put $Z_e = ( e, u_e, D u_e )$. Twice differentiating along $e$ gives
\begin{align}
    L u_{ee} &= -D^2 \sigma_k( D^2 u )[ D^2 u_e, D^2 u_e ] + D^2 f[ Z_e, Z_e ] + f_s u_{ee} \notag \\
    &\geqslant -D^2 \sigma_k( D^2 u )[ D^2 u_e, D^2 u_e ] -C ( 1 + \lambda_1^2 )\notag\\
    &\geqslant  -C ( 1 + \lambda_1^2 ). \label{eq:direction}
\end{align}
To see the lower bound, concavity of $\sigma_k^{1/k}$ gives $D^2 \sigma_k[ T, T ] \leqslant ( 1 - 1/k ) ( D \sigma_k[ T ] )^2 / f$ for every symmetric $T$. Taking $T = D^2 u_e$ yields $D \sigma_k[ T ] = D f[ Z_e ]$, and $\lvert Z_e \rvert^2 \leqslant 1 + M^2 + n^2 \lambda_1^2$.

\subsection{Two spectral estimates}

We first estimate $L \log \lambda_1$ in terms of smooth functions touching $\lambda_1$ from above. This formulation includes points at which the top eigenvalue has multiplicity greater than one.

\begin{lemma}
    \label{lem:upper-contact}
    There exist $\delta \in ( 0, 1/4 ]$ and $K_0 > 0$, depending only on $n$ and $k$, with the following property. Suppose $\lambda_1 \geqslant 1$, $\lambda_1 > K_0 f^{1/k}$, and $\lambda_n \geqslant -\delta \lambda_1$ at an interior point. If $\varphi \in C^2$ satisfies $\varphi \geqslant \lambda_1$ near that point with equality there, then $L \log \varphi \geqslant -C \lambda_1$ at the point.
\end{lemma}
\begin{proof}
    Work in an orthonormal eigenbasis at the point. Write $F_i = \sigma_{k-1}( \lambda \mid i )$, $F_{ij} = \sigma_{k-2}( \lambda \mid ij )$ for $i \ne j$, and $F_{ii} = 0$. The ellipticity gives $F_i > 0$ and $F_{ij} > 0$ for $i \ne j$. Put $D = ( 1 + 2 \delta ) \lambda_1$. For $k < n$, we use the spectral inequality of Dong, Xu, and Zhang \cite[Lemma~3.1]{dxz}. Multiplying their inequality by $f$ and dropping the factor $1 + 1 / ( 1 + 16 k )$ on the right gives, for every $\xi \in \mathbb{R}^n$,
    \begin{align}
        -\sum_{i,j} F_{ij} \xi_i \xi_j + \frac{2}{f} \left( \sum_i F_i \xi_i \right)^2 + \frac{2}{D} \sum_{i>1} F_i \xi_i^2 \geqslant \frac{F_1}{\lambda_1} \xi_1^2. \label{eq:spectral}
    \end{align}
    We may decrease their $\delta$ to ensure $\delta \leqslant 1/4$, since this narrows the spectral range and increases the last term on the left. For $k = n$ the spectrum is positive and $F_i = f / \lambda_i$. In that case the first two terms on the left sum to $f \sum_i ( \xi_i / \lambda_i )^2 + f ( \sum_i \xi_i / \lambda_i )^2$, which already dominates the right-hand side.

    Let $\mu$ be the multiplicity of $\lambda_1$. The eigenvalue contact lemma of Brendle, Choi, and Daskalopoulos \cite[Lemma~5]{bcd}, applied to the least eigenvalue of $-D^2 u$ with lower support $-\varphi$, gives
    \begin{align}
        u_{pqr} &= \delta_{pq} \varphi_r \quad ( 1 \leqslant p, q \leqslant \mu ), \label{eq:bcd-first} \\
        \varphi_{rr} &\geqslant u_{11rr} + 2 \sum_{i>\mu} \frac{u_{1ir}^2}{\lambda_1 - \lambda_i}, \quad 1 \leqslant r \leqslant n. \label{eq:bcd-second}
    \end{align}
In particular $\varphi_r = u_{11r}$, and $u_{1ir} = 0$ for $2 \leqslant i \leqslant \mu$. Since $\lambda_1 - \lambda_i \leqslant D$ for $i > \mu$ by $\lambda_n\geqslant -\delta \lambda_1$, multiplying \eqref{eq:bcd-second} by $F_r$ and using \eqref{eq:bcd-first} in the drift term gives
    \[
        L \varphi \geqslant L u_{11} + \frac{2}{D} \sum_r \sum_{i>1} F_r u_{1ir}^2.
    \]

    To compare this expression with \eqref{eq:spectral}, let $\xi_i = u_{ii1}$. In this eigenbasis the second derivative of $\sigma_k$ is
    \[
        -D^2 \sigma_k[ D^2 u_1, D^2 u_1 ] = -\sum_{i,j} F_{ij} \xi_i \xi_j + \sum_{i \ne j} F_{ij} u_{ij1}^2.
    \]
    In the double sum in the bound for $L \varphi$, the terms with $r = i > 1$ supply the last term on the left of \eqref{eq:spectral}. The distinct terms with $r = 1$ combine with the off-diagonal squares $2 F_{1i} u_{11i}^2$ of the second derivative of $\sigma_k$. Since $F_i - F_1 = ( \lambda_1 - \lambda_i ) F_{1i}$ and $\lambda_1-\lambda_i\leqslant D \leqslant 2 \lambda_1$, their combined coefficient satisfies
    \[
        2 F_{1i} + 2 F_1 / D \geqslant 2 F_i / D \geqslant F_i / \lambda_1 \quad ( i > 1 ).
    \]
    The right-hand side of \eqref{eq:spectral} supplies the corresponding square for $i = 1$. Together these squares control $\lambda_1^{-1} \lvert D \varphi \rvert_F^2$ by \eqref{eq:bcd-first}. All unused squares are nonnegative. Also, $\sum_i F_i \xi_i = D f[ Z_{e_1} ]$. Substituting \eqref{eq:spectral} into the identity in \eqref{eq:direction} thus gives
    \begin{align*}
      &\varphi L\log\varphi\notag \\&=  L \varphi - \lambda_1^{-1} \lvert D \varphi \rvert_F^2 \notag\\
      &\geqslant -D^2\sigma_k(D^2u)[D^2u_1,D^2u_1]+D^2f[Z_{e_1},Z_{e_1}]+f_su_{11}+ \frac{2}{D} \sum_r \sum_{i>1} F_r u_{1ir}^2- \lambda_1^{-1} \lvert D \varphi \rvert_F^2\notag\\
      &\geqslant D^2 f[ Z_{e_1}, Z_{e_1} ] + f_s \lambda_1 - \frac{2}{f} ( D f[ Z_{e_1} ] )^2 \\
        &\geqslant -C \lambda_1^2.
    \end{align*}
    At the contact point $\varphi = \lambda_1 \geqslant 1$. Division by $\lambda_1$ proves the claim.
\end{proof}

\begin{lemma}
    \label{lem:ellipticity}
 Write $W \coloneqq \max_{\overline{\Omega}} \lambda_1$. Suppose $k < n$, $\lambda \in \Gamma_k$, and $\lambda_1 \leqslant W$. If $-\lambda_n \geqslant a W$ for some $a > 0$ and $W > 0$, then $P_k \geqslant c W^{k-1} I$, where $c > 0$ depends only on $n$, $k$, and $a$.
\end{lemma}
\begin{proof}
    Since $\lambda \mid 1 \in \Gamma_{k-1}$,
    \[
        \sigma_j( \lambda \mid 1,n ) = \sigma_j( \lambda \mid 1 ) - \lambda_n \sigma_{j-1}( \lambda \mid 1, n ), \quad 1 \leqslant j \leqslant k - 1.
    \]
    Induction gives $\sigma_{k-1}( \lambda \mid 1, n ) \geqslant ( -\lambda_n )^{k-1}$. Using the notation of the preceding proof, expansion in the two deleted components gives
    \begin{align*}
        \sigma_{k-1}(\lambda|1) \sigma_{k-1}(\lambda|n) - \sigma_k( \lambda ) \sigma_{k-2}(\lambda|1n) &= \sigma_{k-1}( \lambda \mid 1, n )^2 - \sigma_{k-2}( \lambda \mid 1, n ) \sigma_k( \lambda \mid 1, n ) \\
        &\geqslant \frac{1}{k} \sigma_{k-1}( \lambda \mid 1, n )^2.
    \end{align*}
    If $\sigma_k( \lambda \mid 1, n ) \leqslant 0$, the inequality follows from $\sigma_{k-2}( \lambda \mid 1, n ) > 0$, with $\sigma_0 = 1$. This includes $k = n - 1$, since $\sigma_k( \lambda \mid 1, n ) = 0$. If $\sigma_k( \lambda \mid 1, n ) > 0$, apply the normalized Newton inequality at order $k - 1$ in dimension $n - 2$, which gives $\sigma_{k-2}( \lambda \mid 1, n ) \sigma_k( \lambda \mid 1, n ) \leqslant ( k - 1 ) \sigma_{k-1}( \lambda \mid 1, n )^2 / k$. Finally $\lvert \lambda \rvert \leqslant n W$ implies $\sigma_{k-1}(\lambda|n) \leqslant C W^{k-1}$. As $\sigma_{k-1}(\lambda|i) \geqslant \sigma_{k-1}(\lambda|1)$ for every $i$, we obtain $\sigma_{k-1}(\lambda|i) \geqslant c ( -\lambda_n )^{2k-2} W^{1-k} \geqslant c( n, k, a ) W^{k-1}$.
\end{proof}

\section{Concentration of the Hessian energy}
\label{sec:concentration}

Write $W \coloneqq \max_{\overline{\Omega}} \lambda_1$. Since $\lvert D^2 u \rvert \leqslant \Delta u \leqslant n W$, it suffices to bound $W / ( 1 + B )$. We show that if this ratio exceeds a fixed threshold, then a ball of radius $W^{-1}$ contains a set of measure at least $c W^{-n}$ on which the smallest eigenvalue is at most a negative multiple of $W$. By \eqref{eq:energy}, this yields a lower bound for the integral of $E$ on the same ball.

\subsection{Locating a large negative eigenvalue}

For positive parameters $\alpha$ and $\varepsilon$, consider
\[
    G ( x ) \coloneqq e^{\alpha q ( x )} \frac{\lambda_1 ( x )^2}{W^2} + \varepsilon \frac{\Delta u ( x )}{W}.
\]
In the contact set argument, the trace term allows us to isolate $u_{ee}$ for a unit eigenvector $e$ corresponding to the least eigenvalue and to apply \eqref{eq:direction} term by term to the sum $\Delta u - u_{ee}$ over the orthogonal directions.

\begin{lemma}
    \label{lem:center}
    There exist $\alpha, \varepsilon, d_0 > 0$ and $C_0 > 2$ depending only on the data of Theorem~\ref{thm:main} such that, if $W > C_0 ( 1 + B )$, every maximum point $z$ of $G$ on $\overline{\Omega}$ lies in $\Omega$ and satisfies
    \[
        \lambda_1 ( z ) \geqslant d_0 W, \qquad -\lambda_n ( z ) > 2 d_0 W.
    \]
    Moreover, $B / W < d_0 / 2$.
\end{lemma}
\begin{proof}
    Let $\delta \leqslant 1/4$ and $K_0$ be the constants in Lemma~\ref{lem:upper-contact}. Set $m \coloneqq k f_0 / n$. By \eqref{eq:energy} and \eqref{eq:gradient}, $E \geqslant m \lambda_1$ and $L q \geqslant 2 m \lambda_1 - C_q$, where $C_q$ is a constant depending on $q$. Fix $\Lambda > \max \{ 1, K_0 f_1^{1/k}, C_q / m \}$. At every point with $\lambda_1 \geqslant \Lambda$ we then have $Lq \geqslant m \lambda_1$. Summing \eqref{eq:direction} over an orthonormal basis gives $L \Delta u \geqslant -C_* W^2$ whenever $W \geqslant 1$. Increase $C_*$, if necessary, so that the bound in Lemma~\ref{lem:upper-contact} reads $L \log \varphi \geqslant -C_* \lambda_1$. Both uses of $C_*$ depend only on the data of Theorem~\ref{thm:main}.

    First choose $\alpha > 0$ so that $\alpha m - 2 C_* \geqslant 1$ and set $c_\alpha \coloneqq e^{-\alpha M^2 / 2} / \sqrt{2}$ and $d_0 \coloneqq \delta c_\alpha / 2$. Next fix $\varepsilon > 0$ with $n \varepsilon \leqslant 1/2$ and $2 C_* \varepsilon < c_\alpha$. Finally set
    \begin{align}
        C_0 = 1 + \max \left\{ 2, \frac{\Lambda}{c_\alpha}, \frac{4}{\delta c_\alpha} \right\}. \label{eq:C0}
    \end{align}
    Suppose that $W > C_0 ( 1 + B )$, so that $c_\alpha W > \Lambda$ and $B / W < \delta c_\alpha / 4 = d_0 / 2$. At a point where $\lambda_1 = W$ we have $G \geqslant 1$. On $\partial \Omega$, the two summands are bounded above by $e^{\alpha M^2} ( B / W )^2 < 1/2$ and $n \varepsilon B / W < 1/2$, respectively. Consequently every maximum point $z$ of $G$ lies in $\Omega$. For $x \in \overline{\Omega}$ put
    \[
        A ( x ) \coloneqq G ( z ) - \frac{\varepsilon}{W} \Delta u ( x ), \qquad \varphi ( x ) \coloneqq W e^{-\alpha q ( x ) / 2} \sqrt{A ( x )}.
    \]
    Since $A \geqslant 1 - n \varepsilon \geqslant 1/2$, the inequality $G ( x ) \leqslant G ( z )$ gives $\lambda_1 ( x ) \leqslant \varphi ( x )$, with equality at $z$. Thus $\varphi$ is a $C^2$ upper support for $\lambda_1$ at $z$ and $\lambda_1 ( z ) \geqslant c_\alpha W > \Lambda$.

    If $\lambda_n ( z ) \geqslant -\delta \lambda_1 ( z )$, Lemma~\ref{lem:upper-contact} and the lower bound for $Lq$ give
    \[
        2 L \log \varphi + \alpha L q \geqslant ( \alpha m - 2 C_* ) \lambda_1 ( z ) \geqslant c_\alpha W \qquad \text{at } z.
    \]
    On the other hand, $2 \log \varphi + \alpha q = 2 \log W + \log A$, and hence at the same point
    \[
        L \log A = -\frac{\varepsilon}{W A} L \Delta u - \frac{\lvert D A \rvert_F^2}{A^2} \leqslant 2 C_* \varepsilon W < c_\alpha W.
    \]
    This contradiction gives $\lambda_n ( z ) < -\delta \lambda_1 ( z ) \leqslant -\delta c_\alpha W = -2 d_0 W$.
\end{proof}

If $W \leqslant C_0 ( 1 + B )$, then \eqref{eq:main} follows. Suppose henceforth that $W > C_0 ( 1 + B )$ and fix a maximum point $z$ as in Lemma~\ref{lem:center}. Since $\Gamma_n$ is the positive cone, this leaves only $k < n$.

\subsection{An ABP estimate on a ball of radius \texorpdfstring{$W^{-1}$}{1/W}}

Set $d \coloneqq n - k - 1$, and write $D_r \coloneqq \Omega \cap B_r ( z )$.

\begin{proposition}
    \label{prop:lower}
    If $k < n$ and $W > C_0 ( 1 + B )$, then for any maximum point $z$ of $G$ as in Lemma~\ref{lem:center}, we have
    \begin{align}
        \big\lvert \{ x \in D_{1/W} : \lambda_n( x ) < -d_0 W \} \big\rvert \geqslant c W^{-n}. \label{eq:negative-volume}
    \end{align}
   Here $d_0$ is defined in  Lemma~\ref{lem:center}.  In particular,
    \begin{align}
        W^d \int_{D_{1/W}} E \, dx \geqslant c_0, \label{eq:seed}
    \end{align}
    where $c$ and $c_0$ are positive constants depending only on the data of Theorem~\ref{thm:main}.
\end{proposition}
\begin{proof}
    Fix orthogonal unit eigenvectors $v$ and $e$ of $D^2 u ( z )$ for $\lambda_1 ( z )$ and $\lambda_n ( z )$, respectively. All directional derivatives below use these fixed vectors. By Lemma~\ref{lem:center}, $u_{ee} ( z ) < -2 d_0 W$. Set $\eta \coloneqq \varepsilon d_0$.

    To retain a quantity that agrees with $G$ at $z$ and can be differentiated on $D_{1/W}$, use the identity
    \[
        e^{\alpha q} t^2 = \max_{s \geqslant 0} \left( 2 s t - s^2 e^{-\alpha q} \right), \qquad t \geqslant 0.
    \]
    Fix $s_z \coloneqq e^{\alpha q ( z )} \lambda_1 ( z ) / W$, the maximizing parameter at $z$ for $t = \lambda_1 ( z ) / W$. Define
    \begin{align*}
        \psi ( x ) &\coloneqq \frac{2 s_z u_{vv} ( x ) + \varepsilon ( \Delta u ( x ) - u_{ee} ( x ) )}{W} \\
        &\quad - s_z^2 e^{-\alpha q ( x )} - G ( z ) - n \varepsilon W^2 \lvert x - z \rvert^2.
    \end{align*}
    Since $u_{vv} \leqslant \lambda_1$ and $s_z > 0$, the identity above has
     $$2 s_z u_{vv} / W - s_z^2 e^{-\alpha q}\leqslant e^{\alpha q(x)}\frac{\lambda_1^2(x)}{W^2}.$$ Here equality holds at $z$. It follows that
    \begin{align}
        \psi ( z ) &= -\varepsilon u_{ee} ( z ) / W > 2 \eta, \notag \\*
        \psi ( x ) &\leqslant -\varepsilon u_{ee} ( x ) / W - n \varepsilon W^2 \lvert x - z \rvert^2. \label{eq:sliding-barrier}
    \end{align}
    On the spherical boundary of $D_{1/W}$, the bound $\lvert u_{ee} \rvert \leqslant n W$ gives $\psi \leqslant 0$. On $\partial \Omega \cap \overline{B_{1/W} ( z )}$ we have $\psi \leqslant \varepsilon B / W < \eta / 2$. These bounds allow the ball to meet the boundary of the domain.

    We first show that
    \[
        L \psi \geqslant -C W^{k+1} \quad \text{throughout } D_{1/W}.
    \]
    The difference $\Delta u - u_{ee}$ is the sum of the second derivatives along a fixed orthonormal basis of $e^\perp$. Applying \eqref{eq:direction} to these directions and to $v$, and using $s_z \leqslant e^{\alpha M^2}$, shows that the first term in the definition of $\psi$ has
    \[
    L \frac{2 s_z u_{vv} ( x ) + \varepsilon ( \Delta u ( x ) - u_{ee} ( x ) )}{W}\geqslant -CW.
        \]
    By \eqref{eq:gradient},
    \[
        L ( e^{-\alpha q} ) = e^{-\alpha q} \left( -\alpha Lq + \alpha^2 \lvert Dq \rvert_F^2 \right) \leqslant C ( 1 + E ).
    \]
    The entries of $F$ are homogeneous polynomials of degree $k - 1$ in $D^2 u$. Thus
    $\operatorname{tr} F \leqslant C W^{k-1}$ and $E \leqslant C W^{k+1}$. Moreover,
    $$L \lvert x - z \rvert^2 = 2 \operatorname{tr} F - 2 D_p f \cdot ( x - z ) \leqslant C W^{k-1}$$ on $D_{1/W}$. Combining these estimates proves the asserted lower bound for $L \psi$.

    For each $b \in \mathbb{R}^n$ with $\lvert b \rvert \leqslant \eta W / 2$, maximize $\psi ( x ) - b \cdot ( x - z )$ on $\overline{D_{1/W}}$. Its boundary values are at most $\eta$ and its value at $z$ exceeds $2 \eta$. Geometrically, fix $b$ and lower the plane $t = a + b \cdot ( y - z )$ from above the graph of $\psi$ by decreasing $a$. First contact occurs when $a$ equals the maximum just defined. The plane then supports $\psi$ from above at every maximizer, and the boundary comparison places each of these points in the interior. This is the upper contact set construction in the ABP method \cite[Section~3]{cabre}. At every maximizer $x$ we therefore have
    \[
        D \psi ( x ) = b, \qquad D^2 \psi ( x ) \leqslant 0, \qquad \psi ( x ) \geqslant \psi ( z ) - \eta / 2 > \eta.
    \]
    By \eqref{eq:sliding-barrier}, $u_{ee} ( x ) < -d_0 W$ at all these points. Denote their union over the closed ball of slopes by $\mathcal{C}$. The set of maximizing pairs $( x, b )$ is closed in the product of two compact sets. Its projection $\mathcal{C}$ is thus a compact subset of $D_{1/W}$, and $D \psi ( \mathcal{C} )$ contains $B_{\eta W / 2} ( 0 )$.

    At every point of $\mathcal{C}$ we have $\lambda_n \leqslant u_{ee} < -d_0 W$, so Lemma~\ref{lem:ellipticity} gives $F \geqslant c W^{k-1} I$. Combining this bound with $-D^2 \psi \geqslant 0$ and $D \psi = b$ yields
    \[
        c W^{k-1} ( -\Delta \psi ) \leqslant - F^{ij} \psi_{ij} \leqslant C W^{k+1} + K \lvert b \rvert.
    \]
    Hence $\lVert D^2 \psi \rVert \leqslant -\Delta \psi \leqslant C W^2$ and $\lvert \det D^2 \psi \rvert \leqslant C W^{2n}$ on $\mathcal{C}$. The area formula for the locally Lipschitz map $D \psi$ \cite[Section~3.3]{eg} now gives
    \[
        \lvert B_{\eta W / 2} ( 0 ) \rvert \leqslant \lvert D \psi ( \mathcal{C} ) \rvert \leqslant \int_{\mathcal{C}} \lvert \det D^2 \psi \rvert \, dx \leqslant C W^{2n} \lvert \mathcal{C} \rvert.
    \]
    In particular, $\lvert \mathcal{C} \rvert \geqslant c W^{-n}$. Since $\lambda_n \leqslant u_{ee} < -d_0 W$ on this set, this proves \eqref{eq:negative-volume}.
    Finally, \eqref{eq:energy} gives $E \geqslant ( d_0 W )^{k+1}$ on $\mathcal{C}$ and $E \geqslant 0$ everywhere. Integrating over $\mathcal{C}$ and using $d + k + 1 = n$ gives \eqref{eq:seed}.
\end{proof}

\section{Energy on concentric balls}
\label{sec:energy}

Assume $k < n$ and fix the center $z$ obtained in Section~\ref{sec:concentration}. For the energy estimates below we use only $k$-admissibility, the bounds $0 \leqslant f \leqslant f_1$ and $\lvert D u \rvert \leqslant M$, the boundary Hessian bound $B$, and an upper bound for the area of $\partial \Omega$ in balls. In particular, these estimates are independent of $f_0$ and of the derivatives of $f$.

Write $y = x - z$, $D_r = \Omega \cap B_r( z )$, $d = n - k - 1$, and $R = ( 1 + B )^{-1}$. Since the compact smooth boundary $\partial \Omega$ can be covered by finitely many Lipschitz graphs, applying \cite[Theorem~2.8(i)]{eg} to the graph parametrizations gives $$\mathcal H^{n-1}(\partial \Omega \cap B_s(z)) \leqslant C_\Omega s^{n-1}$$ uniformly with respect to $z$ and $s$. For small $s$ this follows from a finite collection of boundary graphs with bounded slopes, and for larger $s$ it follows from the total boundary area.

\begin{lemma}
    \label{lem:trace}
    For $0 < r \leqslant R$, we have
    \begin{align}
        \int_{D_r} \Delta u \, dx \leqslant C r^{n-1}, \quad \int_{D_r} \operatorname{tr} P_k \, dx \leqslant C r^{d+2}. \label{eq:trace}
    \end{align}
    The constant depends only on $n$, $k$, $M$, and $C_\Omega$.
\end{lemma}
\begin{proof}
    Choose a smooth cutoff $\chi$ supported in $B_{2r}( z )$ with $0 \leqslant \chi \leqslant 1$, $\chi = 1$ on $B_r( z )$, and $\lvert D \chi \rvert \leqslant C / r$. For $1 \leqslant j < k$, testing $\operatorname{div}( P_j D u ) = j \sigma_j$ against $\chi^j$ gives
    \begin{align}
        j \int_\Omega \chi^j \sigma_j \, dx
        &= \int_{\partial \Omega} \chi^j \langle P_j D u, \nu \rangle \, dS \notag \\*
        &\quad - j \int_{D_{2r}} \chi^{j-1} \langle D \chi, P_j D u \rangle \, dx, \label{eq:ibp-low}
    \end{align}
    where $\nu$ is the outward unit normal. Here and below, we may integrate by parts on smooth inner parallel domains and pass to the limit by continuity of $D u$ and $D^2 u$ up to $\partial \Omega$.

    On $\partial \Omega$, $P_j$ is a homogeneous polynomial of degree $j - 1$ in the entries of $D^2 u$, so its norm is bounded by $C B^{j-1}$, with $P_1 = I$. Since $P_j \geqslant 0$ and $\operatorname{tr} P_j = ( n - j + 1 ) \sigma_{j-1}$, we obtain
    \[
        \int_{D_{2r}} \chi^j \sigma_j \, dx \leqslant C B^{j-1} r^{n-1} + \frac{C}{r} \int_{D_{2r}} \chi^{j-1} \sigma_{j-1} \, dx.
    \]
    Since $B r \leqslant 1$, then the first term in the right hand side is at most $C r^{n-j}$. Starting from $\sigma_0 = 1$ and $\lvert D_{2r} \rvert \leqslant C r^n$, induction with the same cutoff gives $\int_{D_{2r}} \chi^j \sigma_j \, dx \leqslant C r^{n-j}$. Taking $j = 1$ and $j = k - 1$ gives \eqref{eq:trace}, since $\chi = 1$ on $D_r$, $\sigma_1 = \Delta u$, and $\operatorname{tr} P_k = ( n - k + 1 ) \sigma_{k-1} = ( d + 2 ) \sigma_{k-1}$.
\end{proof}

To use the concentration estimate on $D_{1/W}$, we compare the weighted energies at radii from $2 / W$ to $R$. For $0 < r \leqslant R$, set $\eta_r( x ) = ( 1 - \lvert y \rvert^2 / r^2 )_+$ and define
\[
    \Theta( r ) = r^{-d} \int_{D_r} \eta_r E \, dx, \quad J( r ) = r^{-d-2} \int_{D_r} \lvert ( D^2 u ) y \rvert_F^2 \, dx.
\]
The choice of $\eta_r$ allows both Newton tensor identities below to be expressed in terms of $J( r )$.

\begin{lemma}
    \label{lem:energy-growth}
    For $0 < r \leqslant R$, we have
    \begin{align}
        \Theta( r ) &\leqslant C \sqrt{J( r )} + C ( r / R )^k, \notag \\
        \big\lvert r \Theta'( r ) - 2 ( k + 1 ) J( r ) \big\rvert &\leqslant C ( r / R )^k. \label{eq:pair}
    \end{align}
    The constant depends only on $n$, $k$, $M$, $f_1$, and the boundary area constant $C_\Omega$.
\end{lemma}
\begin{proof}
    The Newton recursion $P_{k+1} = f I - ( D^2 u ) P_k$ and the identity $E = f \Delta u - ( k + 1 ) \sigma_{k+1}$ give
    \[
        \operatorname{div}( - P_{k+1} D u ) = E - f \Delta u.
    \]
    Testing against $\eta_r$, which vanishes on $\partial B_r( z )$, yields
    \begin{align}
        \int_{D_r} \eta_r E \, dx &= \int_{D_r} \eta_r f \Delta u \, dx + \frac{2}{r^2} \int_{D_r} \langle y, ( ( D^2 u ) P_k - f I ) D u \rangle \, dx \notag \\*
        &\quad - \int_{\partial \Omega \cap B_r( z )} \eta_r \langle P_{k+1} D u, \nu \rangle \, dS. \label{eq:ibp-energy}
    \end{align}
    After multiplication by $r^{-d}$, Lemma~\ref{lem:trace} bounds the first term by $C r^k$. The term containing $f \langle y, D u \rangle$ has the same bound since $\lvert y \rvert \leqslant r$ and $\lvert D_r \rvert \leqslant C r^n$. The boundary term is bounded by $C ( B r )^k$ because $\lVert P_{k+1} \rVert \leqslant C B^k$ on $\partial \Omega$. For the remaining integrand, Cauchy--Schwarz in the quadratic form $F = P_k$ gives
    \begin{align*}
        \lvert \langle ( D^2 u ) y, P_k D u \rangle \rvert &\leqslant \lvert ( D^2 u ) y \rvert_F \lvert D u \rvert_F \\*
        &\leqslant M \lvert ( D^2 u ) y \rvert_F ( \operatorname{tr} P_k )^{1/2}.
    \end{align*}
    By H\"older inequality, now in $D_r$, and the trace bound in~\eqref{eq:trace}~give
    \begin{align*}
        &\frac{2}{r^{d+2}} \int_{D_r} \big\lvert \langle ( D^2 u ) y, P_k D u \rangle \big\rvert \, dx \\*
        &\qquad \leqslant 2 M \sqrt{J( r )} \left( r^{-d-2} \int_{D_r} \operatorname{tr} P_k \, dx \right)^{1/2} \leqslant C \sqrt{J( r )}.
    \end{align*}
    This proves the first estimate in \eqref{eq:pair}.

    To differentiate the energy, put $S = ( D^2 u ) P_k ( D^2 u )$. Then $\operatorname{tr} S = E$ and using
   \begin{align}
    P_{k+2} &= \sigma_{k+1} I - ( D^2 u ) P_{k+1}, \notag \\
    P_{k+1}&=  fI-(D^2u)P_k \quad \sigma_{k+1} = \frac{f\Delta u}{k+1}-\frac{E}{k+1},\notag
    \end{align}
     gives
    \begin{align}
        P_{k+2} = S - \frac{E}{k + 1} I + f \left( \frac{\Delta u}{k + 1} I - D^2 u \right). \label{eq:radial-decomposition}
    \end{align}
    For $k = n - 1$ the same identity holds with $P_{n+1} = 0$. Since $D y = I$ and $\operatorname{div} P_{k+2} = 0$, the product rule gives
    \[
        \operatorname{div}( P_{k+2} y ) = \operatorname{tr} P_{k+2}.
    \]
    Testing this identity against $\eta_r$ and using $D \eta_r = - 2 y / r^2$ in $B_r( z )$, we obtain
    \begin{align}\label{eq1}
        &\int_{D_r} \eta_r \operatorname{tr} P_{k+2} \, dx - \frac{2}{r^2} \int_{D_r} \langle P_{k+2} y, y \rangle \, dx \notag\\*
        &\qquad = \int_{\partial \Omega \cap B_r( z )} \eta_r \langle P_{k+2} y, \nu \rangle \, dS.
    \end{align}
    Since $d = n - k - 1$ and $\langle S y, y \rangle = \lvert ( D^2 u ) y \rvert_F^2$, we obtain from~\eqref{eq:radial-decomposition}
    \begin{align}\label{eq2}
        ( k + 1 ) \operatorname{tr} P_{k+2} &= d ( f \Delta u - E ), \notag\\
        ( k + 1 ) \langle P_{k+2} y, y \rangle &= ( k + 1 ) \lvert ( D^2 u ) y \rvert_F^2 - E \lvert y \rvert^2 \notag\\
        &\quad + f \big( \Delta u \lvert y \rvert^2 - ( k + 1 ) \langle ( D^2 u ) y, y \rangle \big).
    \end{align}
Inserting (\ref{eq2}) into (\ref{eq1}) and using the definition of $J$, we obtain
 \begin{align}\label{eq3}
        &-2(k+1)J(r)\notag\\
        &=(k+1)r^{-d}\int_{\partial \Omega \cap B_r( z )} \eta_r \langle P_{k+2} y, \nu \rangle \, dS \notag\\
        &-r^{-d}\int_{D_r}(f\Delta u-E)\left(d\eta_r-\frac{2|y|^2}{r^2}\right) dx-\frac{2(k+1)}{r^{d+2}}\int_{D_r}f\langle (D^2u) y,y\rangle dx.
  \end{align}

    For each $r > 0$ we may differentiate the defining integral for $\Theta$ on the fixed domain $\Omega$. The sphere has Lebesgue measure zero, and $r \partial_r \eta_r = 2 \lvert y \rvert^2 / r^2$ in $B_r( z )$ and it is zero outside. Thus
    \begin{align}\label{eq4}
        r \Theta'( r ) = r^{-d} \int_{D_r} \left( - d \eta_r + \frac{2 \lvert y \rvert^2}{r^2} \right) E \, dx.
    \end{align}

     For any symmetric matrix $A$, the identity $D ( \eta_r y ) = \eta_r I - 2 y \otimes y / r^2$ in $B_r( z )$ gives
    \[
        \operatorname{tr}\big( A D ( \eta_r y ) \big) = \eta_r \operatorname{tr} A - \frac{2}{r^2} \langle A y, y \rangle.
    \]
    In the following, we take $A = \Delta u \, I - ( k + 1 ) D^2 u$. Using (\ref{eq3}), (\ref{eq4}), we obtain
    \begin{align}
        &r \Theta'( r ) - 2 ( k + 1 ) J( r ) \notag \\*
        &= ( k + 1 ) r^{-d} \int_{\partial \Omega \cap B_r( z )} \eta_r \langle P_{k+2} y, \nu \rangle \, dS \notag \\*
        &\qquad - r^{-d} \int_{D_r} f \operatorname{tr} \big( ( \Delta u \, I - ( k + 1 ) D^2 u ) D ( \eta_r y ) \big) \, dx. \label{eq:ibp-radial}
    \end{align}
    When $k = n - 1$, the boundary term vanishes and \eqref{eq:ibp-radial} follows directly by contracting the identity $P_{n+1} = 0$ with $D ( \eta_r y )$ and integrating over $D_r$. In the boundary flux we have $\lvert \eta_r y \rvert \leqslant r$ and $\lVert P_{k+2} \rVert \leqslant C B^{k+1}$, so the first term is bounded in absolute value by $C ( B r )^{k+1}$. Since $\lvert D ( \eta_r y ) \rvert \leqslant C$ and $\lvert D^2 u \rvert \leqslant \Delta u$, the absolute value of the second term is at most $C r^{-d} \int_{D_r} \Delta u \, dx \leqslant C r^k$ by \eqref{eq:trace}. Since $B r \leqslant r / R \leqslant 1$, this proves \eqref{eq:pair}, including the endpoint $d = 0$.
\end{proof}

\begin{proof}[Completion of the proof of Theorem \ref{thm:main}]
    By Lemma~\ref{lem:center}, it remains to consider the case $k < n$ and $W > C_0 ( 1 + B )$, with $C_0 > 2$. Squaring the first bound of \eqref{eq:pair} gives $\Theta^2 \leqslant C J + C ( r / R )^{2k}$. Substitution into the second bound gives
    \[
        r \Theta'( r ) \geqslant c \Theta( r )^2 - C ( r / R )^k, \quad 0 < r \leqslant R.
    \]
    Choose $A > 0$ with $k A \geqslant C + 1$ and set $U( r ) = \Theta( r ) + A ( r / R )^k$. Since $U^2 \leqslant 2 \Theta^2 + 2 A^2 ( r / R )^{2k}$ and $( r / R )^{2k} \leqslant ( r / R )^k$, we obtain $r U' \geqslant c \Theta^2 + ( r / R )^k \geqslant c_1 U^2$. Integrating the derivative of $- 1 / U$ gives
    \begin{align}
        c_1 \log \frac{R}{s} \leqslant \frac{1}{U( s )} - \frac{1}{U( R )} \leqslant \frac{1}{U( s )}, \quad 0 < s < R. \label{eq:log}
    \end{align}
    Take $s = 2 / W < R$. On $D_{1/W}$ we have $\eta_s \geqslant 3 / 4$, so Proposition~\ref{prop:lower} gives
    \begin{align*}
        U( s ) \geqslant \Theta( s ) &\geqslant \frac{3}{4} \left( \frac{W}{2} \right)^d \int_{D_{1/W}} E \, dx \\*
        &\geqslant \frac{3 c_0}{4 \cdot 2^d} \eqqcolon c_* > 0,
    \end{align*}
    where $c_0$ is given in \eqref{eq:seed}. Inequality \eqref{eq:log} now gives $W \leqslant 2 \exp( 1 / ( c_1 c_* ) ) ( 1 + B )$. Combining the two ranges of $W$ and using $\lvert D^2 u \rvert \leqslant n W$ proves \eqref{eq:main}.
\end{proof}

\section*{Acknowledgment}

The original manuscript (comprising 63 pages) was completed on September 21, 2026, with the assistance of the Danus system. Subsequently, with the help of the GPT-6 Astra, we carried out multiple rounds of optimization and refinement of the proof process in the manuscript, ultimately arriving at this present version.

\raggedbottom

\end{document}